\documentclass[12pt,a4paper]{article}
\usepackage{graphicx}
\usepackage{xcolor}
\usepackage{amsmath}
\usepackage{amssymb}
\usepackage{amsthm}
\usepackage{setspace}
\usepackage[
  colorlinks=true,
  linkcolor=black,
  citecolor=black,
  urlcolor=blue,
  bookmarks=true,
  bookmarksnumbered=true,
  unicode=true,
  hypertexnames=false
]{hyperref}

\theoremstyle{definition}
\newtheorem{assumption}{Assumption}

\theoremstyle{plain}
\newtheorem{lemma}{Lemma}
\newtheorem{theorem}{Theorem}
\newtheorem*{example}{Example}

\title{Exponential stability of the semi-implicit Euler method for hybrid stochastic differential delay equations with super-linear coefficients}

\author{
Wei Liu, Can Lv, Xinyi Wang\\
{\small Department of Mathematics, Shanghai Normal University, Shanghai, 200234, China}
}

\date{}

\begin{document}
\maketitle

\begin{abstract}
The stability of the semi-implicit Euler method is proved for a class of hybrid stochastic differential delay equations (HSDDEs), both of whose drift and diffusion coefficient may contain super-linear terms. We focus on the effect of Markovian switching in the HSDDEs and show that the numerical method is able to reproduce the mean-square exponential stability of the underlying stochastic system even when some subsystems are unstable. Numerical simulations are provided to illustrate the theoretical result.  
\end{abstract}

\section{Introduction}

The semi-implicit Euler-Maruyama method, also called the backward Euler–Maruyama method or the drift-implicit Euler–Maruyama method, is probably the most famous implicit numerical method for stochastic ordinary differential equations~\cite{KloedenPlaten1992,MilsteinTretyakov2021}. 

When the drift coefficient contains some super-linear terms, Hu~\cite{Hu1996} investigated the strong convergence of the semi-implicit Euler--Maruyama method. When the diffusion coefficient also contains some super-linear terms, Mao and Szpruch studied the strong convergence, as well as the stability in the almost sure sense, of the method~\cite{MaoSzpruch2013}. Under a coupled monotonicity condition, Wang et al. established the strong convergence for the stochastic theta methods, of which the semi-implicit Euler--Maruyama method is one of the most important special cases~\cite{WangWuDong2020}.

For stochastic ordinary differential equations driven by various noises except Brwonain motion, Higham and Kloeden studied the semi-implicit Euler--Maruyama method for equations driven by Poisson jump noise that can capture sudden changes of the state~\cite{HighamKloeden2005}. For the noise is L\'evy process, Chen and Gan proved the strong convergence of the method~\cite{ChenGan2020}. Garrido-Atienza et al. investigated the case of the fractional Brownian motion that is used to model systems whose noise exhibits long-range dependence~\cite{GarridoAtienzaKloedenNeuenkirch2009}. Deng and Liu established the strong convergence, as well as the polynomial stability, of the method for equations driven by time-changed Brownian motion that can describe the subdiffusion~\cite{DengLiu2020}

Since the future evolution of many stochastic systems depends on their past states rather than merely on their present state, delays are introduced into stochastic ordinary differential equations to capture these memory effects and to model the underlying phenomena realistically~\cite{Mohammed1984}. For linear stochastic delay differential equations with a constant delay, Liu et al.~\cite{LiuCaoFan2004} studied the convergence and stability of the semi-implicit Euler--Maruyama method, and the same authors~\cite{FanLiuCao2007} further investigated its convergence for stochastic pantograph equations. Wu et al.~\cite{WuMaoSzpruch2010} established the almost sure exponential stability of the method for nonlinear stochastic delay differential equations. Wang and Chen took the neutral term into consideration and studied the semi-implicit Euler-Maruyama method for neutral stochastic delay differential equations~\cite{WangChen2011}. For stochastic functional differential equation, Zhou and Jin proved the strong convergence of the method~\cite{ZhouJin2017}, Liu et al. analysed its almost sure exponential stability~\cite{LiuDengHou2018}, and Shi et al. investigated its invariant measures~\cite{ShiWangMaoWu2024}.

As stochastic systems with delays often undergo abrupt structural or parametric changes driven by external regimes, Markovian switching is also introduced so that the system dynamics can switch among different modes according to a Markov chain, capturing both memory effects and regime transitions within a single framework~\cite{MaoYuan2006,NguyenYinZhu2025}. For hybrid stochastic differential delay equations, also called stochastic differential delay equation with Markovian switching, the strong convergence of the semi-implicit Euler-Maruyama method was studied by Zhou for the case of the constant delay~\cite{Zhou2015} and by Zhang and Xie for the case of the time-variable delay~\cite{ZhangXie2019}. The convergence in probability of the method was investigated by Obradovi\'c~\cite{Obradovic2019}.

Move to the stability of the semi-implicit Euler-Maruyama method for hybrid stochastic differential delay equations, the linear case was studied by Rathinasamy and Balachandran~\cite{RathinasamyBalachandran2008} and the super-linear case was investigated by Zhou~\cite{Zhou2015} as well as Zhang and Xie~\cite{ZhangXie2019}. 

It should be noted that few of the above mentioned papers took the effect of the Markovian switching on stability into consideration, when the numerical stability was established. More precisely, in their works all the subsystems involved in the switching are stable, and hence the entire system is stable. However, a remarkable feature of switched systems is that, even when some subsystems are unstable, the overall system may still be stable due to the stabilising effect of the switching.

To our best knowledge, only Zhang et al. focused on numerical reproduction of this feature by using the semi-implicit Euler-Maruyama method~\cite{ZhangLiHuo2019}. In their work, the drift coefficient is allowed to contain some super-linear terms but not the diffusion coefficient. 

In this paper, we move one step further by investigating hybrid stochastic differential delay equations with both drift and diffusion coefficients containing super-linear terms and proving the semi-implicit Euler-Maruyama method to be able to reproduce the mean-square exponential stability for the hybrid system with some unstable subsystems. As the appearance of super-linear terms in the diffusion coefficient, existing tricks are not applicable directly. Therefore, in this paper new techniques need to be developed and results obtained are non-trivial.

The rest of the paper is organised as follows. Notations, the underlying equation, the numerical method and assumptions are introduced in Section \ref{sec:Notandass}. Section \ref{sec:Mai} sees the main results and their proofs. Numerical examples are put in Section \ref{sec:Num}. Some future studies are discussed in Section \ref{sec:Fut}.

\section{Notations and assumptions}
\label{sec:Notandass}
Throughout this paper, let
$(\Omega,\mathcal F,\{\mathcal F_t\}_{t\geq0},\mathbb P)$ be a complete
filtered probability space satisfying the usual conditions. The expectation
with respect to $\mathbb P$ is denoted by $\mathbb E$.

For $x,y\in\mathbb R^n$, let
$\langle x,y\rangle$ denote the Euclidean inner product and let
$|x|$ denote the Euclidean norm. For a matrix
$g\in\mathbb R^{n\times m}$, $|g|$ denotes the Frobenius
norm. For $a,b\in\mathbb R$, we use the notations $ a\wedge b:=\min\{a,b\}$ and $ a\vee b:=\max\{a,b\}$.

For $\tau>0$, let $C([-\tau,0];\mathbb{R}^{d})$  denote the space of all continuous functions
$\varphi:[-\tau,0]\to\mathbb{R}^{d}$, equipped with the norm
\[
\|\varphi\|_{[-\tau,0]}
:=\sup_{-\tau\leq s\leq 0}|\varphi(s)|,
\qquad \varphi \in C([-\tau,0];\mathbb{R}^{d}).
\]

Let $B(t)$ be an $m$-dimensional Brownian motion defined on the probability
space. Let $r(t)$ be a right-continuous Markov chain, independent of $B(t)$,
taking values in the finite state space $\mathcal S=\{1,\ldots,N\}$. Its generator is denoted by
$\Gamma=(\gamma_{ij})_{N\times N}$. Thus,
$\gamma_{ij}\geq0$ for $i\neq j$ and
\begin{equation*}
\sum_{j=1}^N\gamma_{ij}=0,
\qquad i\in\mathcal S.
\end{equation*}

In this paper, we consider the following stochastic differential delay equation
\begin{equation}
dX(t)=f(X(t),X(t-\tau),r(t))\,dt
+g(X(t),X(t-\tau),r(t))\,dB(t)
\label{eq:model}
\end{equation}
for $t\geq0$, with the initial data $r(0)=i_0$ and $X(t)=\xi(t)$ for $t\in[-\tau,0]$, where $\tau>0$ is a constant time delay.  Here
$f:\mathbb R^n\times\mathbb R^n\times\mathcal S\to\mathbb R^n$ and
$g:\mathbb R^n\times\mathbb R^n\times\mathcal S\to\mathbb R^{n\times m}$.

To study the stability of the trivial solution, throughout the whole paper we require
\begin{equation*}
f(0,0,i)=g(0,0,i)=0
\end{equation*}
for every $i \in \mathcal S$. In addition, we also require $\mathbb E\|\xi\|_{[-\tau,0]}^p < \infty$ for any $p \geq 2$.

Now, we present the assumptions. The first assumption is the standard requirement of the local Lipschitz condition on the coefficients.

\begin{assumption}\label{ass:a1}
For each $R>0$, there is $L_R>0$ such that, whenever
$|x_1|\vee|x_2|\vee|y_1|\vee|y_2|\leq R$,
\begin{align*}
&|f(x_1,y_1,i)-f(x_2,y_2,i)|
\vee |g(x_1,y_1,i)-g(x_2,y_2,i)|\\
&\qquad\leq L_R(|x_1-x_2|+|y_1-y_2|),\qquad i\in\mathcal S.
\end{align*}
\end{assumption}

The following assumption is the one-sided Lipschitz condition on the drift coefficient, which will be used to guarantee the well-definedness of the semi-implicit Euler-Maruyama method.
\begin{assumption}\label{ass:a3}
There is $b > 0$ such that for any $x_1,x_2,y \in \mathbb R^n$ and $i \in \mathcal S$
\begin{equation*}
\langle x_1-x_2,f(x_1,y,i)-f(x_2,y,i)\rangle
\leq b|x_1-x_2|^2.
\end{equation*}
\end{assumption}

The next assumption is on the drift coefficient. It should be noted that $c_{1,i}$ in it could take values in $\mathbb R$, which will indicate some subsystems are unstable while others are stable. In addition, such an assumption allows the drift coefficient to contain super-linear terms.
\begin{assumption}
\label{ass:a4a}
There are $q_i>0$, $\alpha>0$, $\theta_1>0$, $c_2\geq0$, and $c_{1,i}\in\mathbb R$ such that
\begin{equation*}
2q_i\langle x,f(x,y,i)\rangle
\leq-\theta_1|x|^{\alpha+2}+c_{1,i}|x|^2+c_2|y|^2,
\end{equation*}
for $x,y \in \mathbb R^n$ and $i\in\mathcal S$.
\end{assumption}

We impose the following assumption on the diffusion coefficient. It should be noted that the term $\sum_{j=1}^N\gamma_{ij}q_j$ helps with mixing the different state of the Markov chain so that those unstable subsystems could be stabilised by those stable subsystems.

\begin{assumption}
\label{ass:a4b}
There are $\theta_2\geq0$ with $\theta_1>\theta_2$, $c_4\geq0$,
$c_{3,i}\in\mathbb R$, and $\eta>0$ such that for $x,y \in \mathbb R^n$ and $i\in\mathcal S$
\begin{equation*}
\Bigl(\sum_{j=1}^N\gamma_{ij}q_j+\eta\Bigr)|x|^2
+(q_i+\eta)|g(x,y,i)|^2
\leq\theta_2|x|^{\alpha+2}+c_{3,i}|x|^2+c_4|y|^2,
\end{equation*}
where $q_i$ and $\alpha$ are constants defined in Assumption \ref{ass:a4a}.
\end{assumption}

The last assumption puts some requirements on the relations among those constants defined in the previous two assumptions.
\begin{assumption}\label{ass:a4c}
The constants in Assumptions~\ref{ass:a4a} and \ref{ass:a4b} satisfy
\begin{equation*}
\max_{i\in\mathcal S}(c_{1,i}+c_{3,i})+c_2+c_4<0.
\end{equation*}
\end{assumption}

For $q_i$ in Assumption \ref{ass:a4a}, set $q_-=\min_iq_i$, and $q_+=\max_iq_i$. Define Lyapunov function
\begin{equation}
\label{eq:V}
V(x,i)=q_i|x|^2,
\qquad x\in\mathbb R^n,\quad i\in\mathcal S,
\end{equation}
which obviously  satisfies
\begin{equation*}
q_-|x|^2\leq V(x,i)\leq q_+|x|^2.
\end{equation*}
In addition, we define 
\begin{equation}
\label{eq:LV}
\mathcal LV(x,y,i)
=2q_i\langle x,f(x,y,i)\rangle
+q_i|g(x,y,i)|^2
+\Bigl(\sum_{j=1}^N\gamma_{ij}q_j\Bigr)|x|^2
\end{equation}
for $x,y \in \mathbb R^n$ and $i \in \mathcal S$.

Now we construct the semi-implicit Euler-Maruyama method for the underlying equation \eqref{eq:model}. 

For the given time delay $\tau > 0$, let the time step be $h=\tau/m$. In the computer simulation, $h$ will be truncated to be a finite number if $\tau/m$ is not finite. Set $t_k=kh$ for $k = -m, -(m-1), \cdots, 0, 1, \cdots$, and denote $Y_k=\xi(t_k)$ for $-m\leq k\leq0$.

First, we discretize $r(t)$ by following the standard approach (see for example \cite{MaoYuan2006} ) to get $r_k$, i.e. $r_k \approx r(t_k)$, $k = 1,2,3,\cdots$.

As a discrete time Markov chain,  the transition matrix of $r_k$ is denoted by $P(h)$, which is calculated by
\begin{equation*}
P(h)=e^{\Gamma h}
=\sum_{\ell=0}^{\infty}\frac{(\Gamma h)^\ell}{\ell!}.
\end{equation*}
In addition, $P_{ij}(h)$ denotes the probability of a transition from state $i$ to
state $j$. In particular, $P(0)=I$ and $P'(0)=\Gamma$, where $I$ is the
$N\times N$ identity matrix.
 
Now, the semi-implicit 
Euler--Maruyama method is defined as
\begin{equation}
\label{eq:scheme}
Y_{k+1}=Y_k+h f(Y_{k+1},Y_{k+1-m},r_{k+1})
+g(Y_k,Y_{k-m},r_k)\Delta B_k
\end{equation}
for $k\geq0$, where $\Delta B_k=B(t_{k+1})-B(t_k)$ is the Brownian motion increment.

As an implicit method, the top priority is to guarantee that only one real solution could be found for each iteration. The following lemma states that the semi-implicit Euler--Maruyama method is well defined under some mild conditions.
\begin{lemma}
\label{lemma:wd}
Suppose that Assumptions \ref{ass:a1} and \ref{ass:a3} hold, and there is an $\hat h > 0$ satisfying $b\hat h<1$, then the 
the semi-implicit 
Euler--Maruyama method \eqref{eq:scheme} is well
defined for any time step $h \in (0,\hat h)$.
\end{lemma}
\begin{proof}
At each step,  \eqref{eq:scheme} requires solving
$z-h f(z,y,i)=u$, where $y$, $i$, and $u$ are known. For
$\Phi(z)=z-h f(z,y,i)$, Assumption~\ref{ass:a3} gives
\begin{equation*}
\langle\Phi(x_1)-\Phi(x_2),x_1-x_2\rangle
\geq(1-bh)|x_1-x_2|^2.
\end{equation*}
Hence $\Phi$ is continuous and strongly monotone when $bh<1$, so
the semi-implicit 
Euler--Maruyama method has a unique solution at every step.
\end{proof}

Based on Lemma \ref{lemma:wd}, we always need the time step to satisfy $h \in (0,\hat h)$ in the rest of the paper.

Before the end of this section, we present the result on the mean-square exponential stability of the underlying equation \ref{eq:model}. Then, in the next section, we will show the semi-implicit 
Euler--Maruyama method \eqref{eq:scheme} to be able to preserve such a property.

\begin{theorem}
\label{thm:exactstab}
Suppose that Assumptions \ref{ass:a1}, \ref{ass:a4a}, \ref{ass:a4b} and \ref{ass:a4c} hold. Then the solution to \eqref{eq:model} is mean-square exponentially stable, i.e. there are positive constants $C$ and $\varepsilon$ such that
\begin{equation*}
\mathbb E|X(t)|^2\leq C\,\mathbb E\|\xi\|_{[-\tau,0]}^2 e^{-\varepsilon t},
\qquad t\geq0.
\end{equation*}
\end{theorem}

Although the proof of the theorem above is quite standard, to keep the paper self-contained we put its proof in Appendix.

\section{Main results}
\label{sec:Mai}

This section contains our main theorem and its proof. But before presenting them, we need Lemma \ref{lem:discrete-a4b}, which will be used in the proof of our main theorem.

From $P(h)$, we define
\begin{equation}
\label{eq:notationqhqb}
\widehat q_i(h)=\sum_{j=1}^NP_{ij}(h)q_j,
\qquad
\overline q_i(h)=\frac{\widehat q_i(h)-q_i}{h}.
\end{equation}
It is clear that
\begin{equation*}
\widehat q_i(h)=q_i+h\overline q_i(h).
\end{equation*}

Moreover, since $P(h)$ is continuously differentiable and $P'(0)=\Gamma$, we have
\begin{equation*}
\lim_{h\to0}\widehat q_i(h)=q_i,
\qquad
\lim_{h\to0}\overline q_i(h)
=\sum_{j=1}^N\gamma_{ij}q_j.
\label{eq:preliminary-q-limits}
\end{equation*}

\begin{lemma}
\label{lem:discrete-a4b}
Assume Assumption~\ref{ass:a4b}. Then there is $h_0>0$ such that, for any 
$h \in (0, h_0)$, any $x,y \in \mathbb R^n$ and $i\in\mathcal S$,
\begin{equation*}
\overline q_i(h)|x|^2+\widehat q_i(h)|g(x,y,i)|^2
\leq\theta_2|x|^{\alpha+2}+c_{3,i}|x|^2+c_4|y|^2.
\end{equation*}
\end{lemma}
\begin{proof}
Let $\eta>0$ be the constant in Assumption~\ref{ass:a4b}. Since
\begin{equation*}
\widehat q_i(h)\to q_i \quad  \text{and} \quad
\overline q_i(h)\to\sum_j\gamma_{ij}q_j
\end{equation*}
as $h\to0$, there is $h_0>0$
such that, for every $0<h\leq h_0$ and every $i$,
\begin{equation*}
\overline q_i(h)\leq\sum_{j=1}^N\gamma_{ij}q_j+\eta \quad \text{and} \quad
\widehat q_i(h)\leq q_i+\eta.
\end{equation*}
Because $|x|^2$ and $|g(x,y,i)|^2$ are nonnegative, it follows that
\begin{align*}
\overline q_i(h)|x|^2+\widehat q_i(h)|g(x,y,i)|^2
&\leq\Bigl(\sum_{j=1}^N\gamma_{ij}q_j+\eta\Bigr)|x|^2
+(q_i+\eta)|g(x,y,i)|^2\\
&\leq\theta_2|x|^{\alpha+2}+c_{3,i}|x|^2+c_4|y|^2,
\end{align*}
where the last inequality is derived from Assumption \ref{ass:a4b}.
\end{proof}

Now, we are ready to state our main result and prove it.

\begin{theorem}\label{thm:numerical}
Suppose that Assumptions~\ref{ass:a1}, \ref{ass:a3}, \ref{ass:a4a}, \ref{ass:a4b} and \ref{ass:a4c} hold.
Then there is $h^*>0$
such that, for every $h \in (0,h^*)$, the semi-implicit Euler-Maruyama method \eqref{eq:scheme} is mean-square exponentially stable, i.e. 
\begin{equation*}
\mathbb E|Y_k|^2\leq C M_\xi e^{-\varepsilon t_k},\qquad k\geq0,
\end{equation*}
for some positive constants $C$ and $\varepsilon$ independent of $k$ and the initial data, where
\begin{equation*}
 M_\xi=\mathbb E\|\xi\|_{[-\tau,0]}^2
+\mathbb E\|\xi\|_{[-\tau,0]}^{\alpha+2}.
\end{equation*}
\end{theorem}

\begin{proof}
Rewrite \eqref{eq:scheme} into 
\begin{equation*}
Y_{k+1}-h f_{k+1}=Y_k+g_k\Delta B_k,
\end{equation*}
taking square and multiplying by $q_{r_{k+1}}$ on both sides give
\begin{equation*}
q_{r_{k+1}}|Y_{k+1}|^2
= q_{r_{k+1}}|Y_k+g_k\Delta B_k|^2
+2h q_{r_{k+1}}\langle Y_{k+1},f_{k+1}\rangle
-h^2q_{r_{k+1}}|f_{k+1}|^2,
\end{equation*}
where
\begin{equation*}
f_{k+1}=f(Y_{k+1},Y_{k+1-m},r_{k+1}) \quad \text{and} \quad
g_k=g(Y_k,Y_{k-m},r_k).
\end{equation*}

Dropping the nonpositive term on the right hand side and applying Assumption \ref{ass:a4a} give
\begin{align}
\label{eq:maineq}
q_{r_{k+1}}|Y_{k+1}|^2 
&\leq q_{r_{k+1}}|Y_k+g_k\Delta B_k|^2 \notag \\
&~+h\Bigl[-\theta_1|Y_{k+1}|^{\alpha+2} 
+c_{1,r_{k+1}}|Y_{k+1}|^2+c_2|Y_{k+1-m}|^2\Bigr].
\end{align}

By directly calculating the first term on the right hand side of the inequality \eqref{eq:maineq}, we have
\begin{equation}
\label{eq:gpart}
q_{r_{k+1}}|Y_k+g_k\Delta B_k|^2 =q_{r_{k+1}}\Bigl(|Y_k|^2
+2\langle Y_k,g_k\Delta B_k\rangle+|g_k\Delta B_k|^2\Bigr),
\end{equation}
Define the filtration
\begin{equation*}
\mathcal F_k=\sigma\bigl\{\xi(s):-\tau\leq s\leq0;\;
B(s),r(s):0\leq s\leq t_k\bigr\}
\end{equation*}
and we estimate the conditional expectation of each of three terms on the right hand side of \eqref{eq:gpart} with respect to $\mathcal F_k$. 

For the first term on the right hand side of \eqref{eq:gpart}, by using those notations defined in \eqref{eq:notationqhqb} and the Markov property of $r_k$ we have
\begin{equation*}
\mathbb E\bigl[q_{r_{k+1}}|Y_k|^2\mid\mathcal F_k\bigr]
=|Y_k|^2\,\mathbb E[q_{r_{k+1}}\mid\mathcal F_k]
=q_{r_k}|Y_k|^2+h\overline q_{r_k}(h)|Y_k|^2
\end{equation*}
where
\begin{align}
\label{eq:estimateqr}
\mathbb E[q_{r_{k+1}}\mid\mathcal F_k]
&=\sum_{j=1}^Nq_j\,\mathbb P(r_{k+1}=j\mid\mathcal F_k)
=\sum_{j=1}^Nq_j\,\mathbb P(r_{k+1}=j\mid r_k) \notag \\
&=\sum_{j=1}^Nq_jP_{r_k,j}(h)
=\widehat q_{r_k}(h).
\end{align}

For the second term on the right hand side of \eqref{eq:gpart}, due to the independence of $\Delta B_k$, $r_{k+1}$ and $\mathcal F_k$ we have
\begin{equation*}
\mathbb E\bigl[q_{r_{k+1}}
\langle Y_k,g_k\Delta B_k\rangle\mid\mathcal F_k\bigr]=0.
\end{equation*}
And for the last term on on the right hand side of \eqref{eq:gpart}, by using \eqref{eq:estimateqr} we have
\begin{equation*}
\mathbb E[q_{r_{k+1}}|g_k\Delta B_k|^2\mid\mathcal F_k]
=\mathbb E[q_{r_{k+1}}\mid\mathcal F_k]\,
\mathbb E[|g_k\Delta B_k|^2\mid\mathcal F_k]=h\widehat q_{r_k}(h)|g_k|^2.
\end{equation*}

Taking conditional expectations on both sides of \eqref{eq:maineq} and using the three estimates above, we have
\begin{align*}
\mathbb E[q_{r_{k+1}}|Y_{k+1}|^2\mid\mathcal F_k]
&\leq q_{r_k}|Y_k|^2+h\overline q_{r_k}(h)|Y_k|^2
+h\widehat q_{r_k}(h)|g_k|^2\\
&~+h\mathbb E\Bigl[-\theta_1|Y_{k+1}|^{\alpha+2}+c_{1,r_{k+1}}|Y_{k+1}|^2+c_2|Y_{k+1-m}|^2
\,\Big|\,\mathcal F_k\Bigr].
\end{align*}

Applying Lemma~\ref{lem:discrete-a4b} and taking expectations on both sides of the inequality above give
\begin{align}
\label{eq:recurrence}
&\quad E[q_{r_{k+1}}|Y_{k+1}|^2] \notag \\
&\leq\mathbb E[q_{r_k}|Y_k|^2]
+h\Bigl[\theta_2\mathbb E|Y_k|^{\alpha+2}
-\theta_1\mathbb E|Y_{k+1}|^{\alpha+2} \notag \\
&~+\mathbb E[c_{3,r_k}|Y_k|^2]
+\mathbb E[c_{1,r_{k+1}}|Y_{k+1}|^2]+c_4\mathbb E|Y_{k-m}|^2
+c_2\mathbb E|Y_{k+1-m}|^2\Bigr].
\end{align}

Due to Assumption \ref{ass:a4c}, we can choose $\varepsilon>0$ such that 
\begin{equation}
\bar c+\varepsilon q_++(c_2+c_4)e^{\varepsilon\tau}<0
\label{eq:rate}
\end{equation}
holds, where $\bar c=\max_i(c_{1,i}+c_{3,i})$. Set $\rho=e^{\varepsilon h}>1$, so $\rho^m=e^{\varepsilon\tau}$.
It is not hard to see 
\begin{align}
\label{eq:rho2}
&\quad \sum_{k=0}^{n}\rho^{k+1}
\Bigl(\mathbb E[c_{1,r_{k+1}}|Y_{k+1}|^2]
+\mathbb E[c_{3,r_k}|Y_k|^2]\Bigr) \notag \\
&\leq \rho\mathbb E[c_{3,r_0}|Y_0|^2]
+\sum_{k=1}^{n}\rho^k
\bar c(\rho)\mathbb E|Y_k|^2 +\rho^{n+1}\mathbb E[c_{1,r_{n+1}}|Y_{n+1}|^2],
\end{align}
where $\bar c(\rho)=\max_{i\in\mathcal S}(c_{1,i}+\rho c_{3,i})$,
and
\begin{align}
\label{eq:rho2jalpha}
&\quad \sum_{k=0}^{n}\rho^{k+1}
\bigl(\theta_2\mathbb E|Y_k|^{\alpha+2}
-\theta_1\mathbb E|Y_{k+1}|^{\alpha+2}\bigr) \notag \\
&=\theta_2\rho\mathbb E|Y_0|^{\alpha+2} +(\theta_2\rho-\theta_1)
\sum_{k=1}^{n}\rho^k\mathbb E|Y_k|^{\alpha+2} -\theta_1\rho^{n+1}\mathbb E|Y_{n+1}|^{\alpha+2}.
\end{align}

Multiplying \eqref{eq:recurrence} by $\rho^{k+1}$ and summing
from $k=0$ to $n$, by using \eqref{eq:rho2} and \eqref{eq:rho2jalpha} we obtain
\begin{align}
\label{eq:weighted}
\rho^{n+1}\mathbb E[q_{r_{n+1}}|Y_{n+1}|^2]
&\leq C M_\xi+\mathcal D_h\sum_{k=1}^{n}\rho^k\mathbb E|Y_k|^2 \notag 
+h(\theta_2\rho-\theta_1)\sum_{k=1}^{n}\rho^k\mathbb E|Y_k|^{\alpha+2} \\
&~+h\rho^{n+1}\mathbb E[c_{1,r_{n+1}}|Y_{n+1}|^2],
\end{align}
where
\begin{equation*}
\mathcal D_h=(\rho-1)q_+
+h\bigl(\bar c(\rho)+c_2\rho^m+c_4\rho^{m+1}\bigr)
\end{equation*}
and $C$ is a general constant independent from $\xi$ and may change from line to line.

It is straightforward to calculate that
\begin{equation*}
\lim_{h \rightarrow 0} \frac{\mathcal D_h}{h} = 
\varepsilon q_++\bar c+(c_2+c_4)e^{\varepsilon\tau}<0,
\end{equation*}
where \eqref{eq:rate} is used to get the last inequality. So, choosing $\bar h$ sufficiently small, we have $\mathcal D_h<0$ and $\theta_2\rho-\theta_1<0$ for any $h \in (0,\bar h)$.

Thus, from \eqref{eq:weighted} we have 
\begin{equation}
\label{eq:weighted2}
\rho^{n+1}\mathbb E[q_{r_{n+1}}|Y_{n+1}|^2]
\leq C M_\xi+h c_{1}\rho^{n+1}\mathbb E|Y_{n+1}|^2,
\end{equation}
where $c_{1}=\max_{i\in \mathcal S} (c_{1,i} \vee 0)$. Since $\mathbb E[q_{r_{n+1}}|Y_{n+1}|^2]
\geq q_-\mathbb E|Y_{n+1}|^2$,
Further choosing $h^*$ small enough such that $q_--h c_{1}>0$ for all $h \in (0,h^*)$, from \eqref{eq:weighted2} we have
\begin{equation*}
(q_--h c_{1})\rho^{n+1}\mathbb E|Y_{n+1}|^2\leq C M_\xi.
\end{equation*}
By using $\rho^{-k}=e^{-\varepsilon t_k}$, we have
\begin{equation*}
\mathbb E|Y_k|^2\leq C M_\xi e^{-\varepsilon t_k},\qquad k\geq0,
\end{equation*}
which completes the proof.

\end{proof}

\section{Numerical examples}
\label{sec:Num}

In this section, we use the following example to illustrate the main theoretical results obtained in previous section. 

\begin{example}\label{ex:switching-dominated}
Let $\tau=1$ and $\mathcal S=\{1,2\}$. Consider the hybrid stochastic
delay differential equation
\begin{equation*}
dX(t)=f(X(t),X(t-1),r(t))\,dt
+g(X(t),X(t-1),r(t))\,dB(t),
\end{equation*}
with initial data $\xi(t)=1$ for $t\in[-1,0]$, where
\begin{equation*}
\begin{array}{lll}
f(x,y,1)=x-x^5,&\quad&g(x,y,1)=0.1x+0.05x^3,\\
f(x,y,2)=-4x-10x^5+0.01y,&\quad&g(x,y,2)=0.5x+0.1x^3,
\end{array}
\end{equation*}
and 
\begin{equation*}
\Gamma=
\begin{pmatrix}
-4&4\\
0.1&-0.1
\end{pmatrix}.
\end{equation*}
\end{example}

Now, for the example we verify each of the five assumptions imposed in Section \ref{sec:Notandass}.

The local Lipschitz condition is clear, so Assumption \ref{ass:a1} is fulfilled.

Since 
\begin{align*}
&\quad(x_1-x_2)\bigl(f(x_1,y,1)-f(x_2,y,1)\bigr)\\
&=|x_1-x_2|^2-(x_1-x_2)(x_1^5-x_2^5)
\leq|x_1-x_2|^2,
\end{align*}
and
\begin{align*}
&\quad(x_1-x_2)\bigl(f(x_1,y,2)-f(x_2,y,2)\bigr)\\
&=-4|x_1-x_2|^2-10(x_1-x_2)(x_1^5-x_2^5)
\leq-4|x_1-x_2|^2,
\end{align*}
Assumption \ref{ass:a3} holds with $b=1$.

To check Assumption \ref{ass:a4a}, we choose $\alpha=4$, $q_1=4$, $q_2=1$. It is clear that
\begin{equation*}
2q_1xf(x,y,1)=8x^2-8x^6 
\end{equation*}
and
\begin{equation*}
2q_2xf(x,y,2)
=-8x^2-20x^6+0.02xy
\leq-7.99x^2-20x^6+0.01y^2.
\end{equation*}
Hence Assumption \ref{ass:a4a} is satisfied  with
\begin{equation}
\theta_1=8,\qquad
c_{1,1}=8,\qquad
c_{1,2}=-7.99,\qquad
c_2=0.01.
\label{eq:exampledrift}
\end{equation}

Since 
\begin{equation*}
\sum_{j=1}^2\gamma_{1j}q_j=-4q_1+4q_2=-12,
\quad \text{and} \quad
\sum_{j=1}^2\gamma_{2j}q_j=0.1q_1-0.1q_2=0.3,
\end{equation*}
by letting $\eta=0.005$ we have  
\begin{equation*}
(-12+\eta)x^2+(4+\eta)|g(x,y,1)|^2 \leq-11.95x^2+1.1x^6,
\end{equation*}
and
\begin{equation*}
(0.3+\eta)x^2+(1+\eta)|g(x,y,2)|^2 \leq0.56x^2+1.1x^6.
\end{equation*}
Thus, Assumption \ref{ass:a4b} holds with
\begin{equation}
\theta_2=1.1,\qquad
c_{3,1}=-11.95,\qquad
c_{3,2}=0.56,\qquad
c_4=0.
\label{eq:examplediffusion}
\end{equation}

It is clear from \eqref{eq:exampledrift} and \eqref{eq:examplediffusion} that
\begin{equation*}
\max_{i\in\mathcal S}(c_{1,i}+c_{3,i})+c_2+c_4
=-3.94<0,
\end{equation*}
which means that Assumption \ref{ass:a4c} holds.

\begin{figure}[htbp]
    \centering
\includegraphics[width=0.85\textwidth]{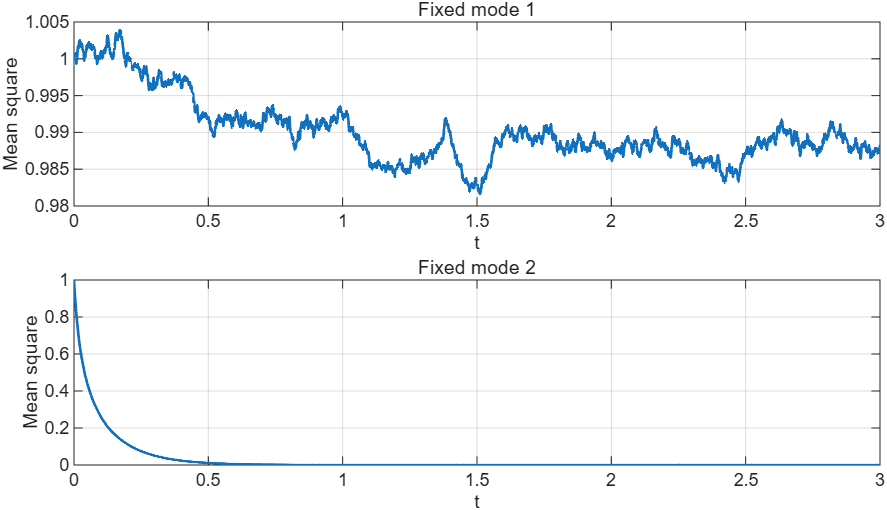}
    \caption{Two subsystems run alone}
    \label{fig:subsystems}
\end{figure}

Using 1000 sample paths with the time step $h=0.01$, we simulate the mean square of the semi-implicit Euler-Maruyama solution. Figure \ref{fig:subsystems} displays the simulation of the subsystem with only mode 1 running (upper plot) and the simulation of the subsystem with only mode 2 running (lower plot), it is clear that the mode 1 is corresponding to an unstable system and the mode 2 is corresponding to an unstable system. This is exactly the situation we mentioned in the abstract and the introduction.

\begin{figure}[htbp]
    \centering    \includegraphics[width=0.85\textwidth]{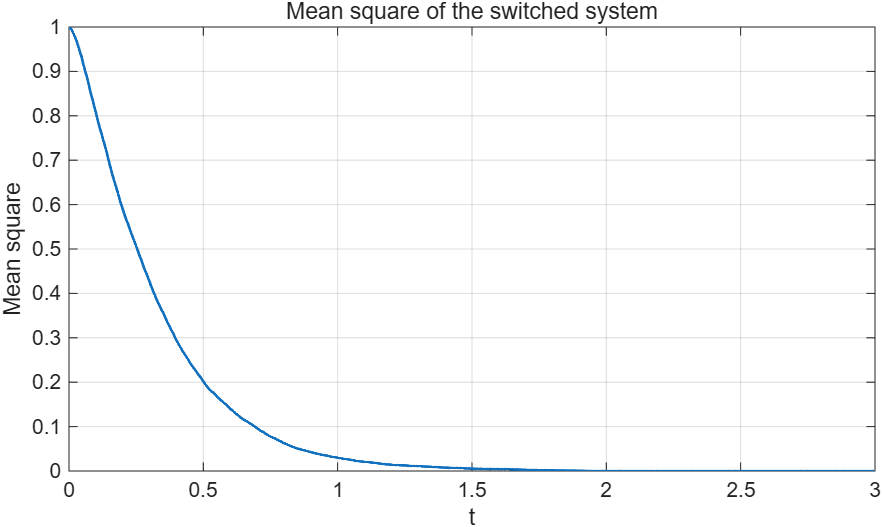}
    \caption{System with Markov switching}
    \label{fig:wholesystem}
\end{figure}

The simulation of the hybrid system with Markov chain controlling the switch between mode 1 and mode 2 is plotted in Figure \ref{fig:wholesystem}. It is clear that the hybrid system is mean-square stable.

\section{Future studies}
\label{sec:Fut}
In this paper, we fill up a gap by showing that the semi-implicit Euler-Maruyama method is able to reproduce the mean-square stability of hybrid stochastic differential delay equations both of whose drift and diffusion coefficients may contain super-linear terms.

A natural question is if it is possible to extend the results to stability of the numerical method in other sense, such as almost sure, $L^p$ or $H_{\infty}$.

Another quite interesting question is whether the result obtained in this paper still holds if the driven noises are changed to other types, like L\'evy process, time-changed Brownian motion or fractional Brownian motion.

\section*{Appendix}
{\bf Proof of Theorem \ref{thm:exactstab}.} 
Since the $\eta$ in Assumption~\ref{ass:a4b} is positive, we set it to be zero and derive from Assumption~\ref{ass:a4b} that
\begin{equation*}
q_i|g(x,y,i)|^2+\Bigl(\sum_{j=1}^N\gamma_{ij}q_j\Bigr)|x|^2
\leq\theta_2|x|^{\alpha+2}+c_{3,i}|x|^2+c_4|y|^2.
\end{equation*}
Adding this inequality to Assumption \ref{ass:a4a} gives
\begin{align*}
&\quad 2q_i\langle x,f(x,y,i)\rangle+q_i|g(x,y,i)|^2
+\Bigl(\sum_{j=1}^N\gamma_{ij}q_j\Bigr)|x|^2\\
&\leq-a|x|^{\alpha+2}
-\lambda_1|x|^2+\lambda_2|y|^2,
\end{align*}
where
\begin{equation*}
a=\theta_1-\theta_2,\qquad
\lambda_1=-\max_i(c_{1,i}+c_{3,i}),\qquad
\lambda_2=c_2+c_4.
\end{equation*}
It is clear that $a>0$ and $\lambda_2\geq0$. Using $V(x,i)$ defined in \eqref{eq:V} and $\mathcal LV(x,y,i)$ defined in \eqref{eq:LV}, we have
\begin{equation*}
\mathcal LV(x,y,i)
\leq-a|x|^{\alpha+2}-\lambda_1|x|^2+\lambda_2|y|^2.
\end{equation*}

Thanks to Assumption \ref{ass:a4c}, we have $\lambda_1>\lambda_2$. So, we can choose $\varepsilon>0$ sufficiently small that
\begin{equation*}
\lambda_1>\varepsilon q_++\lambda_2e^{\varepsilon\tau}.
\end{equation*}
Applying Ito's formula to
$e^{\varepsilon t}V(X(t),r(t))$ yields
\begin{align*}
&\quad \mathbb E\bigl[e^{\varepsilon t}
V(X(t),r(t))\bigr]\\
&\leq q_+\mathbb E\|\xi\|_{[-\tau,0]}^2
+\mathbb E\int_0^{t}e^{\varepsilon s}
\Bigl[(\varepsilon q_+-\lambda_1)|X(s)|^2
+\lambda_2|X(s-\tau)|^2\Bigr]\,ds.
\end{align*}
The nonpositive higher-order term has been discarded. For the delayed term,
the change of variables $u=s-\tau$ gives
\begin{align*}
\int_0^te^{\varepsilon s}|X(s-\tau)|^2\,ds
&=e^{\varepsilon\tau}\int_{-\tau}^{t-\tau}e^{\varepsilon u}|X(u)|^2\,du\\
&\leq\tau e^{\varepsilon\tau}\|\xi\|_{[-\tau,0]}^2
+e^{\varepsilon\tau}\int_0^te^{\varepsilon u}|X(u)|^2\,du.
\end{align*}
Therefore, the coefficient of the remaining current-state integral is
\begin{equation*}
\varepsilon q_+-\lambda_1+\lambda_2e^{\varepsilon\tau}<0,
\end{equation*}
so that integral can also be discarded. Consequently,
\begin{equation*}
q_-\mathbb E\bigl[e^{\varepsilon t}
|X(t)|^2\bigr]
\leq\bigl(q_++\lambda_2\tau e^{\varepsilon\tau}\bigr)
\mathbb E\|\xi\|_{[-\tau,0]}^2.
\end{equation*}
Therefore, we have
\begin{equation*}
\mathbb E|X(t)|^2
\leq\frac{q_++\lambda_2\tau e^{\varepsilon\tau}}{q_-}
\mathbb E\|\xi\|_{[-\tau,0]}^2e^{-\varepsilon t},
\end{equation*}
which proves the theorem.

\end{document}